\documentclass[11pt,a4paper]{article}
\usepackage[T1]{fontenc}
\usepackage{lmodern}
\usepackage[a4paper,left=25.5mm,right=25.5mm,top=23mm,bottom=23.5mm]{geometry}
\usepackage{amsmath,amssymb,amsthm,mathtools,booktabs,microtype}
\usepackage[hidelinks]{hyperref}
\hypersetup{pdftitle={Undecidability of free generation by two integral matrices},
  pdfauthor={Jiang Yang and Xin Zhang},
  pdfsubject={Problem 19.60 of the Kourovka Notebook},
  pdfkeywords={matrix groups, free groups, decidability, right-angled Artin groups}}
\newtheorem{theorem}{Theorem}[section]
\newtheorem{lemma}[theorem]{Lemma}
\newtheorem{proposition}[theorem]{Proposition}
\newtheorem{corollary}[theorem]{Corollary}
\theoremstyle{definition}
\newtheorem{definition}[theorem]{Definition}
\numberwithin{equation}{section}
\newcommand{\Z}{\mathbb Z}
\newcommand{\N}{\mathbb N}
\newcommand{\GL}{\mathrm{GL}}
\newcommand{\SL}{\mathrm{SL}}
\newcommand{\gp}[1]{\langle #1\rangle}
\DeclareMathOperator{\diag}{diag}
\DeclareMathOperator{\dom}{dom}
\newcommand{\doiurl}[1]{\href{https://doi.org/#1}{\nolinkurl{#1}}}
\title{Undecidability of free generation by two integral matrices}
\author{Jiang Yang\qquad Xin Zhang\thanks{Corresponding author.}\\[5pt]
  \normalsize School of Mathematical Sciences, Guangxi Minzu University\\
  \normalsize Nanning, 530006, Guangxi, China\\[3pt]
  \small \href{mailto:yangjiangdy@126.com}{\nolinkurl{yangjiangdy@126.com}} (J. Yang)\qquad
  \small \href{mailto:15247161004@163.com}{\nolinkurl{15247161004@163.com}} (X. Zhang)}
\date{}

\begin{document}
\maketitle

\begin{abstract}
P.~M. Neumann asked whether one can decide if a given tuple of invertible matrices over a principal ideal domain freely generates a group. We give a negative answer over the integers with two matrices of a fixed size. There are fixed matrices $P,Q_*\in\SL_D(\Z)$ for which no algorithm, given a conjugate $Q$ of $Q_*$, distinguishes all pairs freely generating a group of rank two from all pairs whose group contains $\Z^2$. With $P$ fixed and $Q$ unrestricted in $\SL_D(\Z)$, free generation by the pair and abstract freeness of its group are both complete among co-computably enumerable sets under computable many-one reductions. We obtain the matrices from Kazachkov's free subgroup of the pentagon right-angled Artin group. A free product converts subgroup membership into the presence of $\Z^2$, and a cyclic block construction carries this distinction to two generators.
\end{abstract}


\section{Introduction}\label{sec:intro}

Problem~19.60 of the \emph{Kourovka Notebook}, posed by P.~M. Neumann in its nineteenth issue (2018), asks for a decision procedure for free generation by matrices over a principal ideal domain \cite[Problem~19.60, p.~148]{notebook}. Given $X_1,\ldots,X_m$ in $\SL_d(R)$ or $\GL_d(R)$, the question is whether evaluation at these matrices is injective on the free group $F_m$. A single nonempty freely reduced word evaluating to the identity certifies failure. Even over $\Z$, where each such word can be tested exactly, the difficulty is deciding when the search for a relation can end.

Both the coefficient ring and the dimension matter. Stoltenberg-Hansen and Tucker constructed a computable field $E$ with an undecidable set of roots of unity \cite[Theorem~3.4]{roots}. For $z\in E^\times$, the matrix $\diag(z,z^{-1})$ freely generates an infinite cyclic group exactly when $z$ has infinite order. Thus the single-generator problem over this particular field is undecidable. In dimension two over $\Z$, Bastardas and Ventura give an algorithm for deciding whether a new matrix satisfies a nontrivial equation over the subgroup generated by the preceding matrices \cite[Corollary~4.2]{bastardas}. Starting with the trivial group, their algorithm tests a tuple one entry at a time. As long as the preceding entries are a free basis of $H$, the next entry extends that basis precisely when the evaluation from $H*\Z$ is injective.

The two-generator question over the integers was asked explicitly by Holt \cite{holt} and by Eick \cite[p.~1444]{eick}. Breuillard, Eick, Hofmann, Holt and O'Brien give procedures for constructing free pairs in certain matrix groups and for certifying particular pairs by means of cones \cite[Introduction and \S9]{breuillard}. A related question of Detinko concerns the abstract freeness of a finitely generated subgroup of an arithmetic group \cite[Problem~5.2]{icerm}. Dong and Rauzy record the integral-matrix version \cite[Problem~5]{dong}. The distinction matters for a given tuple. For example, $(A,A^2)$ generates an abstractly free group whenever $A$ has infinite order, although the displayed pair satisfies a relation.

Let $K$ be the diagonal halting set. The two outcomes in the following theorem apply simultaneously to free generation and to abstract freeness.

\begin{theorem}\label{thm:main}
There are a positive integer $D$, fixed matrices $P,Q_*\in\SL_D(\Z)$, and a total computable sequence $S_n\in\SL_D(\Z)$ with the following property. Put $Q_n=S_n Q_*S_n^{-1}$. Then
\[
\begin{aligned}
 n\notin K &\quad\Longrightarrow\quad (P,Q_n)\text{ freely generates a group of rank two},\\
 n\in K    &\quad\Longrightarrow\quad \gp{P,Q_n}\text{ contains a subgroup isomorphic to }\Z^2 .
\end{aligned}
\]
With this same $P$, the two subsets of $\SL_D(\Z)$ given by
\[
 \{Q:(P,Q)\text{ freely generates}\},\qquad
 \{Q:\gp{P,Q}\text{ is an abstractly free group}\}
\]
are both co-c.e.-complete under computable many-one reductions.
\end{theorem}

An algorithm as in Problem~19.60 would apply to this single ring, dimension and pair size. It would distinguish the two cases, since every abelian subgroup of a free group is cyclic. This also rules out the proposed algorithm with $\GL_D(\Z)$ as its input group. For one fixed tuple length $m>2$, the construction already works in $\SL_{12}(\Z)$.

The starting point is Kazachkov's construction of a free subgroup with undecidable membership in the right-angled Artin group of a pentagon \cite[Theorem~1.5]{kaz}. We give the part of his construction needed here, including the explicit reduction from $K$. We then adjoin two commuting elements in a free factor. Membership determines whether the two elements can be recovered together. The final step represents a finite tuple on the blocks of a pair of matrices. A separate argument is needed here to ensure that a copy of $\Z^2$ survives in the group generated by the pair.

\section{Preliminaries}\label{sec:prelim}

This section fixes the input conventions for the decision problems and recalls the normal forms used to pass from machine configurations to matrix relations.

\begin{definition}\label{def:free}
For a commutative ring $R$ with identity, $\GL_d(R)$ denotes the group of invertible $d\times d$ matrices, and $\SL_d(R)$ its determinant-one subgroup. A principal ideal domain is an integral domain in which every ideal is generated by one element. Write $F_m=F(y_1,\ldots,y_m)$. A tuple $X=(X_1,\ldots,X_m)$ in a group \emph{freely generates} if $\mathrm{ev}_X:F_m\to\gp{X_1,\ldots,X_m}$, defined by $y_i\mapsto X_i$, has trivial kernel. Its group is \emph{abstractly free} if it is isomorphic to some free group, including the trivial group $F_0$. We use the standard ring and group conventions of \cite[Chaps.~1, 6 and~8]{dummit}.
\end{definition}

Integer matrices are given by their entries. Multiplication, equality, and inversion on $\GL_d(\Z)$ are effective. A set of such inputs is \emph{computably enumerable} (c.e.) if a procedure halts exactly on its members. A set is \emph{co-c.e.} if its complement in the input space is c.e. A computable many-one reduction from $A$ to $B$ is a total computable map $f$ such that $x\in A$ exactly when $f(x)\in B$. A co-c.e. set is complete if every co-c.e. set reduces to it. With $\N=\{0,1,\ldots\}$ and a standard effective numbering $(\varphi_n)$ of the partial computable functions, put
\[
                   K=\{n\in\N:\varphi_n(n)\text{ halts}\}.
\]
The set $K$ is c.e.-complete and undecidable. Hence a reduction from $\N\setminus K$ suffices for co-c.e. hardness \cite{soare}.

For a finite simple graph $\Gamma$, its \emph{right-angled Artin group} $A(\Gamma)$ has one generator per vertex and relations $[v,w]=1$ for its edges. We use $[v,w]=v^{-1}w^{-1}vw$. The corresponding \emph{right-angled Coxeter group} also imposes $v^2=1$ at every vertex. These are graph products of infinite cyclic and order-two groups, respectively. In a graph product, a syllable is a nonidentity element of a vertex group. A word reduces by interchanging consecutive syllables at adjacent vertices, combining syllables from the same vertex group, and removing identities. Two reduced representatives of the same element differ by interchanges \cite[Theorem~2.2]{antolin}. For the Artin groups, in single letters this permits shuffling commuting letters and cancelling adjacent inverse pairs. In particular, if an element is represented by a reduced word on two nonadjacent vertices, any word representing it can be reduced to that very word.

We use the normal form for a free product $G*B$ and Britton's lemma for an HNN extension \cite[Chaps.~I and~IV]{lyndon}. In the free product, a nonempty alternating product of nonidentity elements of the factors is nonidentity. In the extension $\gp{J,e\mid e^{-1}\ell e=\ell\ (\ell\in L)}$ with $L\leq J$, a word containing $e^{\pm1}$ is reduced if it contains no pinch $e^{\mp1} j e^{\pm1}$ with $j\in L$, after grouping the base coefficients. Reduced words for the same element have the same number of stable letters. The normal forms for free groups also give torsion-freeness and the fact that abelian subgroups are cyclic \cite[Chap.~I]{lyndon}.

\section{Main results and proofs}\label{sec:proofs}

\subsection{Encoding the halting set by arithmetic progressions}\label{sub:arith}

A progression rule $(\alpha,p,\beta,q)$, with $\alpha,\beta\in\Z$ and $p,q>0$, sends $\alpha+pk$ to $\beta+qk$ for each $k\in\Z$. Write $j\sim j'$ when a finite path of such steps, traversed in either direction, joins $j$ to $j'$.

\begin{lemma}\label{lem:code}
There are a fixed finite list of $r$ progression rules with disjoint source progressions, an integer $\tau$ in none of their sources, and a computable sequence $N_n$ such that $N_n\sim\tau$ exactly when $n\in K$.
\end{lemma}

\begin{proof}
By Sapir's two-counter universality theorem \cite[Theorem~2.3(a)]{sapir}, fix a deterministic machine with states $0,\ldots,M-1$ whose run from $(1,2^n,0)$ reaches $(0,0,0)$ exactly for $n\in K$. State $0$ has no outgoing command. Following \cite[Proposition~3.3]{kaz}, encode a state $i$ and counters $u,v\geq0$ by
\begin{equation}\label{eq:enc}
                 E(i,u,v)=i+M2^u3^v .
\end{equation}
The residue modulo $M$ gives $i$. In the positive quotient $(E-i)/M$, repeated exact division by $2$ stops after $u$ steps, because the remaining $3^v$ is odd. Repeated division of that remainder by $3$ then takes exactly $v$ steps and leaves $1$. This also decodes $u=0$, $v=0$, and the quotient $1$. On a valid code, the first counter is positive exactly when $2$ divides the quotient, and the second exactly when $3$ divides it.

Let $p=2$ or $3$ according to the counter in the command. A command from state $i$ to state $i'$ is implemented by the following progressions, with $k\in\Z$ throughout.
\[
\begin{array}{@{}ll@{}}
\toprule
\text{Command} & \text{Directed step}\\
\midrule
\text{Increment} & i+Mk\ \longmapsto\ i'+Mpk\\
\text{Decrement if positive} & i+Mpk\ \longmapsto\ i'+Mk\\
\text{Branch if zero} & i+M(\ell+pk)\ \longmapsto\ i'+M(\ell+pk),\quad 1\leq\ell<p\\
\bottomrule
\end{array}
\]
The state residues separate different states. At a single state, an unconditional command excludes every other command. Two compatible alternatives must test the same counter on its zero and positive values, since conditions on different counters can hold simultaneously. Their residue classes are disjoint on all integers. Thus the rules define a partial function $f$ on $\Z$. The table shows that on encoded configurations $f$ performs exactly one machine step and is undefined precisely when no command applies.

Put $\tau=E(0,0,0)=M$ and $N_n=E(1,2^n,0)=1+M2^{2^n}$. The forward orbit of $N_n$ reaches $\tau$ precisely when $n\in K$. To pass to unoriented paths, let $T$ consist of the vertices whose forward orbit reaches $\tau$, allowing zero steps. Since $f$ is undefined at $\tau$, one has $j\in T$ if and only if $f(j)\in T$ for every $j\in\dom(f)$. Thus $T$ is closed under crossing an edge in either direction, and every vertex of $T$ has a path to $\tau$. It is exactly the component of $\tau$. Thus vertices outside the range of~\eqref{eq:enc} cannot create a false acceptance.
\end{proof}

\subsection{A free subgroup of the pentagon group}\label{sub:pentagon}

Let $G=A(C_5)$, with cyclically ordered vertices $a,b,c,d,e$. The subgroup $J=\gp{a,b,c,d}$ is the Artin group of the path $a,b,c,d$, and $L=\gp{a,d}$ is free on $a,d$. These subgroups embed by the graph-product normal form. The two relations involving $e$ express that $e$ centralizes $L$.

\begin{proposition}[Kazachkov's pentagon construction]\label{prop:membership}
For the rules of Lemma~\ref{lem:code}, there is a fixed subgroup $H\leq G$ with an explicit free basis $h_1,\ldots,h_s$, where $s=2r+2$, such that the computable words
\[
                   x_n=b^{N_n-\tau} e b^{\tau-N_n}
\]
satisfy $x_n\in H$ if and only if $n\in K$.
\end{proposition}

\begin{proof}
We give the construction of \cite[Propositions~4.1, 5.1 and~6.1]{kaz}, using paths in its labelled square complex to verify the double cosets and the free basis.

\smallskip
\noindent\emph{The labelled complex.}
Number the rules $1,\ldots,r$ and add the auxiliary rule $(\alpha_0,p_0,\beta_0,q_0)=(0,1,0,1)$. Take two square-tiled planes $A,D$, with horizontal and vertical labels $(b,a)$ and $(d,c)$, respectively. For each $0\le i\le r$ take the square-tiled cylinder
\[
         C_i=\mathbb R^2/\Z(p_i,-q_i)
\]
with labels $(b,c)$. Write $[x,y]_i$ for the image of $(x,y)$. Glue two lines of $C_i$ to the planes by
\[
       [x,0]_i=(x,i)_A,\qquad [\alpha_i,y-\beta_i]_i=(i,y)_D .
\]
These lines are embedded because $p_i,q_i>0$. In the resulting complex $Y$, the two displayed points, with $x=n$ and $y=m$ integers, coincide precisely when
\begin{equation}\label{eq:meet}
            n=\alpha_i+p_i k,\qquad m=\beta_i+q_i k
                 \quad\text{for some }k\in\Z.
\end{equation}
Indeed, the difference of their cylinder coordinates must be an integral multiple of $(p_i,-q_i)$. Different cylinders attach at different levels in each plane. Hence an identification class contains at most one point of each plane, and no other cylinder introduces further identifications at this level. At level zero write $v_n=(n,0)_A=(0,n)_D$, and base $Y$ at $v_0$.

Edge labels map $\pi_1(Y,v_0)$ to $J$. At any vertex there is at most one outgoing edge with each signed label. The square for an incident $a,b$ or $c,d$ pair lies in its plane. The square for an incident $b,c$ pair lies in a cylinder. Indeed, a $b$-edge at an attachment to $A$ and a $c$-edge at an attachment to $D$ are identified with the corresponding cylinder edges. Consequently, every shuffle of a path label can be performed across a square with endpoints fixed, and every letter cancellation removes a backtrack. The normal form in Section~\ref{sec:prelim} now contracts any loop with trivial label in $J$. It also shows that a path whose label represents an element of $L$ can be changed, keeping its endpoints, to the path labelled by the freely reduced $a,d$-word for that element.

Set $U$ equal to the image of $\pi_1(Y,v_0)$. Each cylinder attached to $A$ along a line contributes one infinite cyclic factor to the fundamental group. The plane $D$ then attaches along $r+1$ disjoint lines. Using the line in $C_0$ to join the basepoints, van Kampen's theorem \cite[\S1.2]{hatcher} gives one additional free generator for each of the other $r$ lines. An explicit basis of $U$ is
\[
\begin{aligned}
 z_i&=a^i b^{p_i}c^{-q_i}a^{-i}         &&(0\le i\le r),\\
 w_i&=a^i b^{\alpha_i}c^{-\beta_i}d^{-i} &&(1\le i\le r).
\end{aligned}
\]
Here $z_i$ traverses the period of $C_i$, and $w_i$ crosses $C_i$ from its first attaching line to its second and returns through $D$. The injectivity just proved identifies these loops with a free basis in $J$.

\smallskip
\noindent\emph{Double cosets and the terminal component.}
Consider the $a$-line at $b$-coordinate $n$ in $A$ and the $d$-line at $c$-coordinate $m$ in $D$. By~\eqref{eq:meet} they meet at an auxiliary vertex if $n=m$, and at a rule vertex for each transition $n\mapsto m$. A path on these lines joins $v_j$ to $v_{j'}$ exactly when $j\sim j'$. In one direction each change of line records such an intersection. In the other direction one traverses the lines between successive intersections. If the path has label $\ell\in L$, the loop based at $v_0$ gives $b^j\ell b^{-j'}\in U$. Conversely, if this last element lies in $U$, follow $b^{-j}$ from $v_j$ to $v_0$, take a loop representing it, and follow $b^{j'}$ to $v_{j'}$. The resulting label represents $\ell$ and hence reduces to an $a,d$-path with these endpoints. Existence of such an $\ell$ is exactly equality of the two double cosets. Thus
\begin{equation}\label{eq:double}
                  U b^j L=U b^{j'}L \quad\Longleftrightarrow\quad j\sim j'.
\end{equation}

The union of $a$- and $d$-lines in the component of $v_\tau$ is a tree. To see this, form the incidence graph whose vertices are the lines and whose edges are their intersection points, retaining one edge per point. Contract the auxiliary edge for each index. What remains in this component is the graph of $f$ on the vertices that reach $\tau$. Give a vertex its first hitting time of $\tau$. Every edge joins consecutive levels, and each vertex of positive level has exactly one edge towards the preceding level. A vertex of maximal level on a cycle would have two such edges. There are no loops in this component, so the contracted graph is a tree. Restoring the disjoint auxiliary edges splits each vertex into two joined by an edge and preserves this property. Any finite cycle in the union of the lines would lie over a finite subtree of the incidence graph. Induction on the number of its edges excludes such a cycle, since each leaf line meets the other lines at just one point.

Put $V=b^{-\tau}Ub^\tau$. A word of $V\cap L$ gives a closed path at $v_\tau$ by the same path reduction used for~\eqref{eq:double}. Its reduced $a,d$-word must be empty, since a tree has no nonempty reduced closed path. Thus $V\cap L=1$.

\smallskip
\noindent\emph{Adjoining the fifth vertex.}
In the HNN extension $G=\gp{J,e\mid e^{-1}\ell e=\ell\ (\ell\in L)}$, Britton's lemma gives $H=\gp{V,e}\cong V*\gp{e}$, since $V\cap L=1$. A basis consists of $e$ and the words $b^{-\tau}z_i b^\tau$ and $b^{-\tau}w_i b^\tau$ with the indices above. For $g\in J$ we also have
\begin{equation}\label{eq:stable}
                     geg^{-1}\in H\quad\Longleftrightarrow\quad g\in VL .
\end{equation}
If $g=v\ell$ with $v\in V$ and $\ell\in L$, then $geg^{-1}=vev^{-1}$. Conversely, a reduced word in $V*\gp{e}$, expanded in individual stable letters, remains HNN-reduced in $G$. If it represents $geg^{-1}$ it must have exactly one stable letter, with positive sign by the exponent sum of $e$. Hence $geg^{-1}=v_0ev_1$ for some $v_0,v_1\in V$. Now $e^{-1}(v_0^{-1}g)e=v_1g\in J$, so Britton's lemma gives $v_0^{-1}g\in L$.

For $g=b^{j-\tau}$, the condition $g\in VL$ is equivalent, after multiplication on the left by $b^\tau$, to $b^j\in U b^\tau L$. By~\eqref{eq:double} this holds exactly when $j\sim\tau$. Taking $j=N_n$ and applying Lemma~\ref{lem:code} proves the assertion. All basis words use only the fixed finite rule list.
\end{proof}

\subsection{Integral tuples with one varying entry}\label{sub:tuple}

\begin{lemma}\label{lem:join}
Let $H\le G$ be free on $h_1,\ldots,h_s$, and let $B=\gp{t,u\mid[t,u]=1}\cong\Z^2$. For $x\in G$ consider the tuple
\[
                 h_1,\ldots,h_s,\ t,\ xux^{-1}\qquad\text{in }G*B .
\]
If $x\in H$, its subgroup is $H*B$. If $x\notin H$, the displayed elements form a free basis.
\end{lemma}

\begin{proof}
For $x\in H$, the tuple generates both $t$ and $u=x^{-1}(xux^{-1})x$. The subgroup generated by $H$ and $B$ in $G*B$ is $H*B$ by the alternating normal form.

For $x\notin H$, map $H*\gp{T}*\gp{U'}$ to $G*B$ by $T\mapsto t$ and $U'\mapsto xux^{-1}$, where both added factors are infinite cyclic. Write a reduced word involving one of these factors as
\[
               h_0 W_1^{m_1}h_1\cdots W_l^{m_l}h_l
\]
with $h_i\in H$, $W_i\in\{T,U'\}$ and $m_i\ne0$. If $W_i=W_{i+1}$, then $h_i\ne1$. Put $c_i=1$ when $W_i=T$ and $c_i=x$ when $W_i=U'$. The $G$-element between the $i$th and $(i+1)$st $B$-syllables in the image is $c_i^{-1}h_i c_{i+1}$. For equal $c_i,c_{i+1}$ it is a conjugate of a nonidentity element. For distinct $c_i,c_{i+1}$ its vanishing would imply $x\in H$. The $B$-syllables are nonzero powers of $t$ or $u$, so a $B$-syllable survives even when $l=1$. Words entirely in $H$ retain their value. This proves injectivity.
\end{proof}

\begin{lemma}\label{lem:rep}
For $G=A(C_5)$ there is an effective embedding $\iota:G*\Z^2\hookrightarrow\SL_{12}(\Z)$.
\end{lemma}

\begin{proof}
The adjacent vertices $a,b$ generate a copy of $\Z^2$ in $G$. In $G*\gp{v}$, where $v$ has infinite order, set $t=vav^{-1}$ and $u=vbv^{-1}$. Between two consecutive syllables from $v\gp{a,b}v^{-1}$ in an alternating word there is a nonidentity element of $G$. It separates the intervening $v^{-1}$ and $v$ in free-product normal form. Hence $G$ and $v\gp{a,b}v^{-1}$ generate their free product, a copy of $G*\Z^2$ in $G*\gp{v}$.

The latter is the Artin group of the six-vertex graph $C_5\sqcup\{v\}$. We describe its integral representation to keep track of the dimension and determinant. For each vertex $w$ use a copy of the infinite dihedral group $\gp{s_w^+,s_w^-\mid(s_w^+)^2=(s_w^-)^2=1}$. Take their graph product over the six-vertex graph. This is a right-angled Coxeter group on twelve involutions. The map $w\mapsto s_w^+s_w^-$ is injective on each cyclic vertex group, since each nonzero power of the product is reduced in $C_2*C_2$. A reduced word retains its sequence of vertex groups and each syllable stays nontrivial, giving injectivity on the Artin group \cite[Theorem~2.2]{antolin}. Button also records the resulting dimension bound for integral representations \cite[p.~144]{button}.

Number the involutions from $1$ to $12$. Define a symmetric matrix $\mathcal B=(\beta_{ij})$ by $\beta_{ii}=1$. For $i\ne j$, set $\beta_{ij}=0$ on the edges of the Coxeter graph and $\beta_{ij}=-1$ elsewhere. The canonical Coxeter representation assigns to the $i$th involution the reflection
\[
                       R_i(z)=z-2(\mathcal B z)_i e_i,
\]
where $e_i$ is the $i$th coordinate vector. This representation is faithful \cite[Corollary~6.12.11]{davis}. Each $R_i$ is integral, negates $e_i$, and induces the identity modulo its span, so its determinant is $-1$. Each Artin generator therefore has determinant $1$. The formula computes the matrix of every input word.
\end{proof}

\begin{corollary}\label{cor:tuple}
Put $m=2r+4$. There is a computable sequence of $m$-tuples in $\SL_{12}(\Z)$ with the first $m-1$ entries fixed and the last entry conjugate to a fixed matrix. For $n\notin K$ the tuple freely generates $F_m$. For $n\in K$ the generated group is isomorphic to $F_{m-2}*\Z^2$.
\end{corollary}

\begin{proof}
Apply Lemma~\ref{lem:join} with the basis and the word $x_n$ of Proposition~\ref{prop:membership}, then apply $\iota$ from Lemma~\ref{lem:rep}. In the membership case both factors of $H*\Z^2$ are torsion-free, and every finite-order element of a free product is conjugate into a factor by cyclic reduction. The resulting group is therefore torsion-free as well as containing $\Z^2$. The last matrix is $\iota(x_n)\iota(u)\iota(x_n)^{-1}$.
\end{proof}

\subsection{Two generators and the decision problems}\label{sub:pair}

To encode the tuple by a pair, we arrange its entries on a cycle of blocks. On the free side a single coordinate detects every relation in the kernel of the block permutation. On the other side, that coordinate is a quotient, so one must show that the commuting elements lift to a subgroup of the full block action.

\begin{lemma}\label{lem:subdirect}
Suppose $\Delta$ is torsion-free and contains $\Z^2$. For $1\le k<\infty$, let $S\le\Delta^k$ be a subdirect product, meaning that each coordinate projection maps $S$ onto $\Delta$. Then $S$ contains $\Z^2$.
\end{lemma}

\begin{proof}
Choose an inclusion-minimal set $I$ of coordinates whose joint projection is injective on $S$. The full set works, and $I$ is nonempty since $S$ maps onto $\Delta$. If $|I|=1$, then $S\cong\Delta$. Otherwise identify $S$ with its image in $\Delta^I$. Deleting any $i\in I$ leaves a nontrivial kernel, so $S$ contains an element $s_i\ne1$ supported only at $i$. For distinct $i,j$, the elements $s_i,s_j$ commute. If $s_i^u s_j^v=1$, their respective coordinates force $u=v=0$ by torsion-freeness. They generate $\Z^2$ in $S$.
\end{proof}

\begin{lemma}\label{lem:upper}
For pairs of invertible integral matrices of a given size, the complements of marked freeness and abstract freeness are both c.e.
\end{lemma}

\begin{proof}
For marked freeness, evaluate all nonempty freely reduced words on the pair $(A,B)$ and stop at the first identity. For abstract freeness first test whether $A$ and $B$ commute. In the commuting case, the algorithm of Babai, Beals, Cai, Ivanyos and Luks \cite{babai}, applied to commuting invertible matrices over $\mathbb Q$ with target the identity, computes the full lattice
\[
                \Lambda=\{(u,v)\in\Z^2:A^uB^v=I\}.
\]
Smith normal form determines the rank and the torsion of $\Z^2/\Lambda$. This quotient is free as a group exactly when it is trivial or infinite cyclic.

In the noncommuting case, if the subgroup is abstractly free, its rank is at least two. Its abelianization is generated by two elements, so the rank is exactly two. Every generating pair of $F_2$ is a free basis. Indeed, for a surjective endomorphism $\psi$ of $F_2$, precomposition with $\psi$ permutes the finite set $\operatorname{Hom}(F_2,T)$ for every finite group $T$. Every such homomorphism therefore kills $\ker\psi$, which is trivial by residual finiteness of free groups \cite[Chap.~I]{lyndon}. It follows that on the noncommuting branch the search for a marked relation halts precisely on the abstractly nonfree inputs.
\end{proof}

\begin{proof}[Proof of Theorem~\ref{thm:main}]
Write the tuple of Corollary~\ref{cor:tuple} in its displayed order as
\[
                    (C,B_0,\ldots,B_{k-1}),\qquad k=m-1=2r+3.
\]
Only $B_{k-1}$ depends on $n$. Denote by $\Delta$ the subgroup generated by all these entries. On $\bigoplus_{i=0}^{k-1}V_i$ with $V_i=\Z^{12}$ use column vectors. Let $P$ take $V_i$ identically to $V_{i+1}$ for $0\le i<k-1$, and take $V_{k-1}$ to $V_0$ by $C$. Set $Q_n=\diag(B_0,\ldots,B_{k-1})$. The block permutation has sign $(-1)^{12(k-1)}=1$, and $\det C=1$. Thus both matrices are in $\SL_D(\Z)$ with $D=12(2r+3)$. Replacing the last block of $Q_n$ by $\iota(u)$ gives a fixed $Q_*$. With $S_n=\diag(I,\ldots,I,\iota(x_n))$, we obtain $Q_n=S_nQ_*S_n^{-1}$. All operations defining $S_n$ terminate on every $n$, regardless of the machine's run.

Let $F=F(p,q)$ and let $N$ be the kernel of the map $F\to\Z/k\Z$ with $p\mapsto1$, $q\mapsto0$. Let $\rho$ evaluate $p,q$ at $P,Q_n$. The permutation of blocks detects every word outside $N$. The index-$k$ subgroup $N$ has the free basis
\begin{equation}\label{eq:schreier}
              p^k,\quad p^{-j}q p^j\quad (0\le j<k).
\end{equation}
Indeed, the covering of the two-loop graph has a $p$-cycle of length $k$ and a $q$-loop at each vertex. The negative $p$-paths of lengths $0,\ldots,k-1$ from the base vertex form the paths in a spanning tree. The omitted $p$-edge and the $q$-loops give~\eqref{eq:schreier} by the spanning-tree basis theorem \cite[\S1.A]{hatcher}. On $V_0$ the respective actions are $C$ and $B_j$. In particular, $P^j$ takes $V_0$ to $V_j$ before the return block $C$ is used.

For $n\notin K$, these coordinate matrices freely generate on the displayed basis. Thus the action on $V_0$ is faithful on $N$. Together with the block permutation this proves that $\ker\rho=1$.

For $n\in K$, the diagonal block image $S=\rho(N)$ projects onto $\Delta$ on $V_0$. Identify $V_i$ with $V_0$ using $P^i$. The restriction of $\rho(w)$ to $V_i$ in these coordinates equals the restriction of $\rho(p^{-i}wp^i)$ to $V_0$. Since conjugation by $p^i$ preserves $N$ in both directions, the image on every coordinate is exactly $\Delta$. Consequently $S$ is a subdirect product in $\Delta^k$. Corollary~\ref{cor:tuple} gives $\Delta\cong F_{m-2}*\Z^2$, a torsion-free group. By Lemma~\ref{lem:subdirect}, $\Z^2$ embeds in $S\le\gp{P,Q_n}$.

Finally $n\mapsto Q_n$ reduces $\N\setminus K$ to each of the two sets in Theorem~\ref{thm:main}. Lemma~\ref{lem:upper} applies to every $Q\in\SL_D(\Z)$ with this fixed $P$, including commuting inputs. It supplies both co-c.e. upper bounds and completes the proof.
\end{proof}

\medskip
\noindent\textbf{Declaration on the use of artificial intelligence.}
OpenAI's ChatGPT assisted with the literature search, the development and checking of parts of the proofs, and the preparation of the English text. The authors take responsibility for the mathematical claims and their attribution.

\end{document}